\documentclass[12pt]{article}
\usepackage{amsthm,amsmath}
\usepackage{needspace}
\usepackage{amscd}
 \usepackage{amssymb}
 \usepackage{hyperref}
 \usepackage[nocompress]{cite}
 \usepackage[all]{xypic}
 \usepackage{mathtools}
 \usepackage[utf8]{inputenc}
  \newtheorem{lemma}{Lemma}[section]
 \newtheorem{corollary}[lemma]{Corollary}
 
 \newtheorem{theorem}[lemma]{Theorem}
 \newtheorem{proposition}[lemma]{Proposition}
 
 \newtheorem{remark}[lemma]{Remark}

\usepackage[utf8]{inputenc} 

\def\includegraphics{}

\usepackage{tikz,xcolor,hyperref}

\definecolor{lime}{HTML}{A6CE39}
\DeclareRobustCommand{\orcidicon}{
	\begin{tikzpicture}
	\draw[lime, fill=lime] (0,0)
	circle[radius=0.16]
	node[white]{{\fontfamily{qag}\selectfont \tiny \.{I}D}};
	\end{tikzpicture}
	\hspace{-2mm}
}
\foreach \x in {A, ..., Z}{%
	\expandafter\xdef\csname orcid\x\endcsname{\noexpand\href{https://orcid.org/\csname orcidauthor\x\endcsname}{\noexpand\orcidicon}}
}

\usepackage{amscd}
\usepackage{amsmath,amssymb,mathrsfs}
\usepackage{hyperref}
\usepackage[all]{xypic}
\usepackage{times}
\usepackage{inputenc}
\usepackage{titlesec}

\def\inf{\operatorname{inf}}

\allowdisplaybreaks[1]
\allowdisplaybreaks[4]

 \usepackage{amsthm}

\advance\headheight1.15pt

\newcommand{\hd}{H(\mathbb{D})}

\newcommand{\hg}{\mathcal {H}_{g}}   
\newcommand{\comment}[1]{}

\begin{document}

\baselineskip=8pt
\title{\fontsize{15}{0}\selectfont Two-weight boundedness criteria for generalized Hilbert operators on analytic coefficient spaces}

\author{\fontsize{11}{0}\selectfont
	Lin yan Su$^{a}$  and Pengcheng Tang$^{*,a,b}$
	\\ \fontsize{10}{0}\it{  $^{a}$School of Mathematics and Statistics, Hunan University of Science and Technology,}
	\\ \fontsize{10}{0}\it{ Xiangtan, Hunan 411201, China}
\\ \fontsize{10}{0}\it{$^{b}$ Hunan Provincial University Key Laboratory of Multidimensional System Analysis and Intelligent Computing,}
\\ \fontsize{10}{0}\it{Hunan University of Science and Technology, Xiangtan, Hunan, 411201, China}
}

\date{}
\maketitle
\thispagestyle{empty}
\begin{center}

\textbf{\underline{ABSTRACT}}
\end{center}
\ \ \ \ \ Let \(w=(w_n)_{n\geq 0}\) and \(v=(v_n)_{n\geq 0}\) be positive weight sequences, and let
\[
\ell_A^p(w)
=
\left\{
f(z)=\sum_{n=0}^{\infty}a_nz^n\in H(\mathbb D):
\sum_{n=0}^{\infty}|a_n|^pw_n<\infty
\right\}.
\]
For an analytic symbol $g(z)=\sum_{n=0}^{\infty}b_nz^n$,
we consider the generalized Hilbert operator
\[
\hg f(z)=\int_0^1 f(t)g'(tz)\,dt.
\]

 In this paper, we characterize the symbols
for which \(\hg:\ell_A^p(w)\to\ell_A^q(v)\) is bounded, where
\(1\leq p, q<\infty\) and the two spaces have independent
coefficient weights. 
For \(1<p\leq q<\infty\),   the characterization consists of two  explicit testing conditions arising from the weighted discrete
Hardy and Copson inequalities. For \(p=1\) and \(1\leq q<\infty\),  we show that \(\hg:\ell_A^1(w)\to\ell_A^q(v)\) is bounded if and only
if the images of the normalized monomials \(z^k/w_k\) are uniformly
bounded in \(\ell_A^q(v)\). For $1\leq q<p<\infty$, two summability conditions give the corresponding norm
estimate, and boundedness is equivalent to compactness. 

As an application, we show that for certain power weights the  testing
conditions reduce to a single estimate on dyadic blocks of the Taylor
coefficients of \(g\). We also recover several known boundedness criteria
for \(\hg\), including those for Dirichlet-type spaces and for analytic
coefficient spaces with logarithmic weights.

\begin{flushleft}
{\bf{Keywords:}}  Hilbert type operators. Beurling–Sobolev spaces. Boundedness.
\end{flushleft}
\begin{flushleft}
{\bf{MSC 2020:}} 47B37, 47A30, 46A45
\end{flushleft}

\let\thefootnote\relax\footnote{$^*$Corresponding Author}
\let\thefootnote\relax\footnote{ Pengcheng Tang: www.tang-tpc.com@foxmail.com}
\let\thefootnote\relax\footnote{ Linyan Su: 1932877930@qq.com}
\vspace{1cm}
%

\section{Introduction} \label{Sec:Intro}

\ \ \  \ \ \  Throughout this paper, $\mathbb D=\{z\in\mathbb C:|z|<1\}$
denotes the open unit disc, and \(H(\mathbb D)\) denotes the space of analytic functions on \(\mathbb D\). 
For \(1\leq p<\infty\), let \(p'\) denote the conjugate exponent of \(p\),
defined by \(1/p+1/p'=1\), with the convention \(1/\infty=0\).


For  \(1<p<\infty\), the classical Hilbert
double-series inequality states that, for \(a=(a_k)_{k\geq0}\in\ell^p\)
and \(c=(c_n)_{n\geq0}\in\ell^{p'}\),
\[
  \sum_{n=0}^{\infty}\sum_{k=0}^{\infty}
  \frac{|a_k|\,|c_n|}{n+k+1}
  \leq \frac{\pi}{\sin(\pi/p)}
       \|a\|_{\ell^p}\,\|c\|_{\ell^{p'}}.
\]
Hilbert first proved the inequality for \(p=2\),  Schur
\cite{Schur1911}  showed that the optimal constant in this case
is \(\pi\). 
Hardy and M.~Riesz extended the inequality to general conjugate
exponents. The constant \(\pi/\sin(\pi/p)\) is optimal
\cite[Theorem~323]{HardyLittlewoodPolya}.
By \(\ell^p\)-duality, this sharp inequality gives the exact norm
of the Hilbert matrix \(\mathcal H=((n+k+1)^{-1})_{n,k\geq0}\) on
\(\ell^p\):
\[
  \|\mathcal H\|_{\ell^p\to\ell^p}
  = \frac{\pi}{\sin(\pi/p)}, \qquad 1<p<\infty.
\]

Athanasiou \cite{Athanasiou2023} characterized
the finite positive Borel measures on \([0,1]\) that induce bounded
generalized Hilbert matrices on \(\ell^p\), \(1\leq p\leq\infty\),
and obtained an exact formula for their norms. Lebesgue measure gives
the classical Hilbert matrix.


The Hilbert matrix also acts on analytic functions through their
Taylor coefficients. For
\(f(z)=\sum_{k=0}^{\infty}a_kz^k\in H(\mathbb D)\), its action is
formally given by
\[
  \mathcal H (f)(z)
  = \sum_{n=0}^{\infty}
    \left(\sum_{k=0}^{\infty}\frac{a_k}{n+k+1}\right)z^n.
\]

The Hilbert matrix operator  have been studied on Hardy spaces, Bergman spaces, Dirichlet-type spaces, the Bloch space, and several related spaces of analytic functions; see, for example,
\cite{dia1,bell,BellavitaStylogiannis2025,LanuchaNowakPavlovic2012,jk,GalanopoulosEtAl2014}.

For polynomials \(f\), the identity
\(\int_0^1 t^{n+k}\,dt=1/(n+k+1)\) gives the integral representation
\[
  \mathcal H (f)(z)
  = \int_0^1 \frac{f(t)}{1-tz}\,dt,
  \qquad z\in\mathbb D.
\]
The kernel has the form \(g_{0}'(tz)\), where \(g_{0}(z)=-\log(1-z)\).  Motivated by this integral representation,
Galanopoulos, Girela, Pel\'aez, and Siskakis
\cite{GalanopoulosEtAl2014} studied the generalized Hilbert operator
obtained by replacing \(g_{0}\) with an arbitrary symbol
\(g(z)=\sum_{n=0}^{\infty}b_nz^n\in H(\mathbb D)\), namely
\begin{equation}\label{eq:def-Hg}
  \hg (f)(z)=\int_0^1 f(t)\,g'(tz)\,dt,
  \qquad z\in\mathbb D.
\end{equation}

For general analytic symbols, Galanopoulos et al. \cite{GalanopoulosEtAl2014} studied the boundedness of  $\hg$ on the Hardy spaces, the
Bergman spaces and on the Dirichlet type spaces. Pel\'aez and R\"atty\"a \cite{PelaezRattya2013} studied
\(\hg:A^p_\omega\to A^q_\omega\) for regular radial Bergman weights
satisfying a Muckenhoupt-type condition .



 A weight sequence $w=(w_n)_{n\geq0}$ is a sequence  of positive real
numbers satisfying 
\begin{equation}\label{eq:inf}
                  \lim_{k \rightarrow \infty}\inf w_{k}^{1/k}\geq 1.
                   \end{equation}

 Let \(1\leq p<\infty\) and let 
\(w=(w_n)_{n\geq0}\)  be a  weight sequence, the weighted analytic $\ell^{p}$  space is defined by 
\begin{equation*}\label{eq:space-def}
  \ell_A^p(w)
  =
  \left\{
    f(z)=\sum_{n=0}^{\infty}a_nz^n\in H(\mathbb D):
    \|f\|_{\ell_A^p(w)}^p
    :=\sum_{n=0}^{\infty}|a_n|^p w_n<\infty
  \right\}.
\end{equation*}
Condition \eqref{eq:inf} ensures that every sequence
\(a\in\ell^p(w)\) defines an analytic function in \(\mathbb D\).

If the weight \(w\) satisfies $  \liminf_{n\to\infty} w_n^{1/n}\geq 1$,
then every sequence \(a\in\ell^p(w)\) defines an analytic function
\(f(z)=\sum_{n=0}^{\infty}a_nz^n\) on \(\mathbb D\). Indeed,
\(|a_n|\leq \|a\|_{\ell^p(w)}w_n^{-1/p}\) gives
\(\limsup_{n\to\infty}|a_n|^{1/n}\leq 1\). Every power weight \(w_n=(n+1)^\alpha\), \(\alpha\in\mathbb R\),
satisfies \eqref{eq:inf}.

For the constant weight \(w_n=1\), we write \(\ell_A^p\) for the
classical analytic coefficient space \(\ell_A^p(w)\). In particular,
\(\ell_A^1\) is the analytic Wiener algebra and \(\ell_A^2\) is the
Hardy space \(H^2\). For a detailed treatment of  \(\ell_A^p\), see the
monograph by Cheng, Mashreghi and Ross \cite{ChengMashreghiRoss2020}.

For \(p=2\), the power weights \(w_n=(n+1)^\alpha\), \(\alpha\in\mathbb R\),
give the Dirichlet-type Hilbert spaces \(\mathcal D_\alpha=\ell_A^2(w)\).
The choices \(\alpha=-1\) and \(\alpha=1\) yield the Bergman space \(A^2\)
and the classical Dirichlet space \(\mathcal D\), respectively, with
equivalent norms.



For Dirichlet-type Hilbert spaces induced by doubling radial weights
satisfying two additional Muckenhoupt-type conditions, 
 Pel\'aez and Seco \cite[Theorem~1]{PelaezSeco2018} obtained a criterion for  the Schatten classes of the  generalized Hilbert operators \(\hg\). 
On classical Dirichlet
space \(\mathcal D\), Galanopoulos and Girela showed that \(\hg\) is
bounded if and only if
\[
  \sum_{k=N}^{\infty}k|b_k|^2
  =O\!\left(\frac{1}{\log N}\right)
  \qquad (N\to\infty)
\]
\cite[Theorem~1]{GalanopoulosGirela2025}.  The second author of this paper characterized
boundedness of  \(\hg\)  between Dirichlet-type Hilbert spaces with independent
power weights  \cite{Tang2026Dirichlet}. 
For \(1<p<\infty\), Galanopoulos and Girela showed that boundedness
of \(\hg\) on the unweighted coefficient space \(\ell_A^p\) is
equivalent to boundedness of the Rhaly matrix associated with the
Taylor coefficients of \(g\)
\cite[Theorem~A]{GalanopoulosGirelaRhaly2026}.
Another example is the Hardy--Littlewood coefficient space \(HL(p)\),
which corresponds to \(w_n=(n+1)^{p-2}\). Daskalogiannis,
Galanopoulos and Papadimitrakis \cite{DaskalogiannisEtAl2025}  proved that the classical Hilbert matrix operator
has norm \(\pi/\sin(\pi/p)\) on \(HL(p)\) for \(1<p<\infty\).
The function spaces considered in the aforementioned works are all special cases of
\(\ell_A^p(w)\) for suitable choices of \(p\) and \(w\). Motivated by these results, we characterize the analytic symbols \(g\)
for which \(\hg:\ell_A^p(w)\to\ell_A^q(v)\) is bounded, where \(w\)
and \(v\) are given weights and \(1\leq p, q<\infty\).

For \(g(z)=\sum_{n=0}^{\infty}b_nz^n \in \hd\). If
\(f(z)=\sum_{k\geq0}a_kz^k\) is a polynomial, then termwise integration
in \eqref{eq:def-Hg} gives
\begin{equation}\label{eq:coefficient-intro}
   \widehat{\hg f}(n)
   =(n+1)b_{n+1}\int_0^1 t^n f(t)\,dt
   =(n+1)b_{n+1}\sum_{k=0}^{\infty}\frac{a_k}{n+k+1},
   \qquad n\geq0.
\end{equation}
Thus the \(n\)-th Taylor coefficient of \(\hg f\) is \((n+1)b_{n+1}\)
times the corresponding coefficient of \(\mathcal H f\). Its boundedness is therefore governed by a
two-weight inequality for the Hilbert matrix, with  weight \(w\)
and 
\[
   u_n=(n+1)^q|b_{n+1}|^qv_n,\qquad n\geq0.
\]


To state our first criterion, we split the Hilbert matrix into its two
triangular parts. For every nonnegative sequence \(x=(x_k)_{k\geq0}\),
\begin{equation*}\label{eq:basic-decomp-intro}
   \sum_{k=0}^{\infty}\frac{x_k}{n+k+1}
   \asymp
   \frac{1}{n+1}\sum_{k=0}^{n}x_k
   +\sum_{k=n+1}^{\infty}\frac{x_k}{k+1},
   \qquad n\geq0.
\end{equation*}
For \(1<p\leq q<\infty\), the weighted Hardy inequality for the first
term and the weighted Copson inequality for the second lead,
respectively, to the testing quantities
\begin{equation}\label{eq:A-def}
   \mathcal A_{p,q}(g;w,v)
   :=
   \sup_{m\geq0}
   \left(\sum_{n=m}^{\infty}|b_{n+1}|^qv_n\right)^{1/q}
   \left(\sum_{k=0}^{m}w_k^{-1/(p-1)}\right)^{1/p'}
\end{equation}
and
\begin{equation}\label{eq:B-def}
   \mathcal B_{p,q}(g;w,v)
   :=
   \sup_{m\geq0}
   \left(\sum_{n=0}^{m}(n+1)^q|b_{n+1}|^qv_n\right)^{1/q}
   \left(\sum_{k=m+1}^{\infty}
      \frac{w_k^{-1/(p-1)}}{(k+1)^{p'}}\right)^{1/p'}.
\end{equation}
Here and below, we use the convention \(0\cdot\infty=0\) in the
testing conditions.

 Our first theorem shows that  \(\hg:\ell_A^p(w)\to\ell_A^q(v)\) is bounded
if and only if both testing quantities are finite.

\begin{theorem}\label{thm:main}
  Let \(1<p\leq q<\infty\), let \(w\) and \(v\) be positive weight
  sequences, and let \(g(z)=\sum_{n=0}^{\infty}b_nz^n\in H(\mathbb D)\).
  Then \(\hg:\ell_A^p(w)\to\ell_A^q(v)\) is bounded if and only if
  \[
    \mathcal A_{p,q}(g;w,v)<\infty
    \quad\text{and}\quad
    \mathcal B_{p,q}(g;w,v)<\infty.
  \]
  In this case,
  \begin{equation}\label{eq:norm-equivalence}
    \|\hg\|_{\ell_A^p(w)\to\ell_A^q(v)}
    \asymp \mathcal A_{p,q}(g;w,v)+\mathcal B_{p,q}(g;w,v),
  \end{equation}
  with comparison constants depending only on \(p\) and \(q\).
  
\end{theorem}


At \(p=1\), let \(e_k(z)=z^k\), so that \(e_k/w_k\) is a normalized
monomial in \(\ell_A^1(w)\). Every polynomial
\(f=\sum_{k=0}^{N}c_k(e_k/w_k)\) satisfies
\(\|f\|_{\ell_A^1(w)}=\sum_{k=0}^{N}|c_k|\).
Our second main result shows that \(\hg\) is bounded if and only if
\(\sup_{k\geq0}\|\hg(e_k/w_k)\|_{\ell_A^q(v)}<\infty\),
in which case this supremum equals the operator norm.

\begin{theorem}\label{thm:p1}
  Let \(1\leq q<\infty\), let \(w\) and \(v\) be positive weight
  sequences, and let \(g(z)=\sum_{n=0}^{\infty}b_nz^n\in H(\mathbb D)\).
  Then \(\hg:\ell_A^1(w)\to\ell_A^q(v)\) is bounded if and only if
  \begin{equation}\label{eq:p1-condition}
    \mathcal C_{1,q}(g;w,v)
    :=
    \sup_{k\geq0}\frac{1}{w_k}
    \left(\sum_{n=0}^{\infty}
      \frac{(n+1)^q|b_{n+1}|^qv_n}{(n+k+1)^q}\right)^{1/q}
    <\infty.
  \end{equation}
  In this case,
  \begin{equation}\label{eq:p1-norm}
    \|\hg\|_{\ell_A^1(w)\to\ell_A^q(v)}=\mathcal C_{1,q}(g;w,v).
  \end{equation}
\end{theorem}

For \(1 \leq q<p<\infty\), put \(1/r=1/q-1/p\). In this range we define
\begin{align}
 \mathcal D_{p,q}(g;w,v)
 &:=\left[
 \sum_{m=0}^{\infty} w_m^{-1/(p-1)}
 \left(\sum_{n=m}^{\infty}|b_{n+1}|^q v_n\right)^{r/q}
 \left(\sum_{k=0}^{m} w_k^{-1/(p-1)}\right)^{r/q'}
 \right]^{1/r},\label{eq:lower-A}\\
 \mathcal E_{p,q}(g;w,v)
 &:=\left[
 \sum_{m=1}^{\infty}\frac{w_m^{-1/(p-1)}}{(m+1)^{p'}}
 \left(\sum_{n=0}^{m-1}(n+1)^q |b_{n+1}|^q v_n\right)^{r/q}
 \left(\sum_{k=m}^{\infty}\frac{w_k^{-1/(p-1)}}{(k+1)^{p'}}\right)^{r/q'}
 \right]^{1/r}.\label{eq:lower-B}
\end{align}
The convention \(0\cdot\infty=0\) applies in \eqref{eq:lower-B}. When \(q=1\), we have \(r=p'\) and \(q'=\infty\).
In this case, the factors with exponent \(r/q'=0\) are omitted in
\eqref{eq:lower-A} and \eqref{eq:lower-B}.

\begin{theorem}\label{thm:lower}
Let \(1\leq q<p<\infty\), let \(w\) and \(v\) be weight sequences, and
let \(g(z)=\sum_{n\ge0}b_nz^n\in H(\mathbb D)\). The following conditions
are equivalent.
\begin{enumerate}
 \item The operator \(\hg:\ell_A^p(w)\to\ell_A^q(v)\) is bounded.
 \item Both \(\mathcal D_{p,q}(g;w,v)\) and \(\mathcal E_{p,q}(g;w,v)\) are finite.
 \item   The operator \(\hg:\ell_A^p(w)\to\ell_A^q(v)\) is compact.
\end{enumerate}
In this case,
\begin{equation}\label{eq:lower-norm}
  \|\hg\|_{\ell_A^p(w)\to\ell_A^q(v)}\asymp_{p,q}\mathcal D_{p,q}(g;w,v)+\mathcal E_{p,q}(g;w,v).
\end{equation}
\end{theorem}


This paper is organized as follows: Section~\ref{sec:preliminaries} gives the coefficient formula and recalls the two-weight Hardy
and Copson inequalities. Section~\ref{sec:main} proves Theorems~\ref{thm:main},  \ref{thm:p1} and \ref{thm:lower}.
Section~\ref{sec:power} derives a dyadic criterion for certain  power weights and treats the
Dirichlet type spaces as well as logarithmic weights. 
It concludes with the dyadic and endpoint criteria for \(1<q<p<\infty\). 

As usual, the notation \(X\lesssim Y\) means that $X\leq CY$
for a positive constant \(C\) independent of the relevant variables. We write $X\asymp Y$
if both \(X\lesssim Y\) and \(Y\lesssim X\) hold.

\section{Preliminaries}
\label{sec:preliminaries}

We now give a sufficient condition on \(w\) under which the coefficient
formula \eqref{eq:coefficient-intro} extends from polynomials to every
\(f\in\ell_A^p(w)\).

For \(1\leq p<\infty\), put
\[
  \mathfrak S_p(w)
  =\left\|\left(\frac{w_k^{-1/p}}{k+1}\right)_{k\geq0}\right\|_{\ell^{p'}}.
\]

\begin{proposition}\label{prop:series-representation}
	Let \(1\leq p<\infty\) and  let \(w=(w_k)_{k\geq0}\) be a positive
	weight sequence. Suppose that 
	$	f(z)=\sum_{k=0}^{\infty}a_kz^k\in\ell_A^p(w)$
	and $g(z)=\sum_{n=0}^{\infty}b_nz^n\in H(\mathbb D)$.
If $\mathfrak S_p(w)<\infty$, then \(f\in L^1([0,1))\), the integral (\ref{eq:def-Hg})
	converges absolutely for every \(z\in\mathbb D\), and
	\begin{equation}\label{eq:Hg-series-form}
		\hg f(z)
		=\int_0^1 f(t)g'(tz)\,dt=
		\sum_{n=0}^{\infty}
		(n+1)b_{n+1}
		\left(
		\sum_{k=0}^{\infty}
		\frac{a_k}{n+k+1}
		\right)z^n.
	\end{equation}
	Moreover, both the inner series and the outer series in
	\eqref{eq:Hg-series-form} converge absolutely, and the outer series
	converges uniformly on compact subsets of \(\mathbb D\).
\end{proposition}

\begin{proof}
By Tonelli's theorem and H\"older's inequality,
\begin{equation}\label{eq:absolute-coefficient-moment}
   \int_0^1 |f(t)|\,dt
   \leq \sum_{k=0}^{\infty}\frac{|a_k|}{k+1}
   \leq \mathfrak S_p(w)\,\|f\|_{\ell_A^p(w)}<\infty.
\end{equation}
Thus \(f\in L^1([0,1))\). 
Since \(n+k+1\geq k+1\), \eqref{eq:absolute-coefficient-moment}
also justifies termwise integration in
\begin{equation}\label{eq:moment-series}
   \int_0^1 f(t)t^n\,dt
   =\sum_{k=0}^{\infty}\frac{a_k}{n+k+1},
   \qquad n\geq0,
\end{equation}
where the series converges absolutely. Finally, for each \(0<r<1\),
\[
   \sum_{n=0}^{\infty}(n+1)|b_{n+1}|r^n
   \int_0^1 |f(t)|t^n\,dt
   \leq \|f\|_{L^1([0,1))}
   \sum_{n=0}^{\infty}(n+1)|b_{n+1}|r^n<\infty.
\]
Hence we may expand \(g'(tz)\) and integrate term by term.
Substituting \eqref{eq:moment-series} gives \eqref{eq:Hg-series-form},
with absolute and uniform convergence on \(|z|\leq r\).
\end{proof}

\begin{lemma}\label{cor:B-implies-series}
Let \(w\) and \(v\) be weight sequences, and let
\(g(z)=\sum_{n\ge0}b_nz^n\in H(\mathbb D)\) be nonconstant.
Suppose that one of the following conditions holds.
\[
\begin{array}{ll}
 1<p\le q<\infty, & \mathcal B_{p,q}(g;w,v)<\infty;\\
 1<q<p<\infty,    & \mathcal E_{p,q}(g;w,v)<\infty;\\
  1=p\le q<\infty, & \mathcal C_{1,q}(g;w,v)<\infty.
\end{array}
\]
Then \(\mathfrak S_p(w)<\infty\). In particular, \eqref{eq:Hg-series-form}
holds for every \(f\in\ell_A^p(w)\).

\end{lemma}

\begin{proof}
	Since \(g\) is nonconstant, there exists \(m_0\geq0\) such that
	$
	b_{m_0+1}\neq0.
	$
	For $1<p\le q<\infty$, set
	\[
	D_{m_0}
	=
	\left(
	\sum_{n=0}^{m_0}
	(n+1)^q|b_{n+1}|^qv_n
	\right)^{1/q}.
	\]
	Because \(v_{m_0}>0\) and \(b_{m_0+1}\neq0\), we have
	\[
	D_{m_0}
	\geq
	(m_0+1)|b_{m_0+1}|v_{m_0}^{1/q}
	>0.
	\]
	By the definition of \(\mathcal B_{p,q}(g;w,v)\),
	\[
	D_{m_0}
	\left(
	\sum_{k=m_0+1}^{\infty}
	\frac{w_k^{-\frac{1}{p-1}}}{(k+1)^{p'}}
	\right)^{1/p'}
	\leq
	\mathcal B_{p,q}(g;w,v).
	\]
	Hence
	\[
	\sum_{k=m_0+1}^{\infty}
	\frac{w_k^{-\frac{1}{p-1}}}{(k+1)^{p'}}
	<\infty.
	\]
	Since \(w_k>0\), the finite initial sum
	\[
	\sum_{k=0}^{m_0}
	\frac{w_k^{-\frac{1}{p-1}}}{(k+1)^{p'}}
	\]
	is also finite. Therefore,
	\[
	\sum_{k=0}^{\infty}
	\frac{w_k^{-\frac{1}{p-1}}}{(k+1)^{p'}}
	<\infty.
	\]
	
If $p=1$, for each \(k\geq0\), the
definition of \(\mathcal C_{1,q}(g;w,v)\) in \eqref{eq:p1-condition}
gives
\[
\begin{aligned}
  \mathcal C_{1,q}(g;w,v)
  &\geq \frac{1}{w_k}
    \left(\sum_{n=0}^{\infty}
      \frac{(n+1)^q |b_{n+1}|^q v_n}{(n+k+1)^q}
    \right)^{1/q} \\
  &\geq \frac{(m_{0}+1)|b_{m_{0}+1}|v_{m_{0}}^{1/q}}{(m_{0}+k+1)w_k}
   \geq \frac{|b_{m_{0}+1}|v_{m_{0}}^{1/q}}{(k+1)w_k}.
\end{aligned}
\]
The last inequality follows from \(m_{0}+k+1\leq(m_{0}+1)(k+1)\). Since
\(|b_{m_{0}+1}|v_{m_{0}}^{1/q}>0\)  for all  \(k\geq 0\), we have that
\[
  \mathfrak S_1(w)
  =\sup_{k\geq0}\frac{1}{(k+1)w_k}
  \leq \frac{\mathcal C_{1,q}(g;w,v)}{|b_{m_{0}+1}|v_{m_{0}}^{1/q}}
  <\infty.
\]

Finally, suppose \(1<q<p<\infty\). In the summand with \(m=m_0+1\)
in \eqref{eq:lower-B}, the sum over \(n\) is positive because
\(b_{m_0+1}\ne0\). Hence \(\mathcal E_{p,q}(g;w,v)<\infty\) implies
\[
 \sum_{k=m_0+1}^{\infty}\frac{w_k^{-1/(p-1)}}{(k+1)^{p'}}<\infty ,
\]
and hence \(\mathfrak S_p(w)<\infty\). 

The conclusion now follows from Proposition~\ref{prop:series-representation}.
\end{proof}

\begin{remark}
	If \(g\) is constant, then \(g'\equiv0\), so the defining integral gives \(\hg f=0\) for every \(f\in\ell_A^p(w)\).
\end{remark}

For the general theory of weighted Hardy inequalities, see
\cite{KufnerPerssonSamko2017,OpicKufner1990}.
We use Bennett's discrete two-weight Hardy inequality
\cite[Theorem~2]{Bennett1987} for the lower-triangular part
of the Hilbert matrix.

\begin{lemma}\label{prop:Hardy}
	Let $1<p\leq q<\infty$,	
	and let \(U=(U_n)_{n\geq0}\) be nonnegative and
    \(W=(W_n)_{n\geq0}\) strictly positive. Define
	\[
	\mathsf Sx(n)=\sum_{k=0}^{n}x_k.
	\]
	Then
	\begin{equation}\label{eq:Hardy-inequality}
		\left(
		\sum_{n=0}^{\infty}
		|\mathsf Sx(n)|^qU_n
		\right)^{1/q}
		\leq
		C
		\left(
		\sum_{k=0}^{\infty}|x_k|^pW_k
		\right)^{1/p}
	\end{equation}
	for every \(x\in\ell^p(W)\) if and only if
	\begin{equation*}\label{eq:Hardy-condition}
	 \mathcal{E}_{p,q}(U,W)
		:=
		\sup_{m\geq0}
		\left(
		\sum_{n=m}^{\infty}U_n
		\right)^{1/q}
		\left(
		\sum_{k=0}^{m}W_k^{1-p'}
		\right)^{1/p'}
		<\infty.
	\end{equation*}
	Furthermore, the best constant in \eqref{eq:Hardy-inequality} satisfies
	\[
	C\asymp \mathcal{E}_{p,q}(U,W),
	\]
	where the comparison constants depend only on \(p\) and \(q\).
\end{lemma}

The following discrete Copson inequality follows from Sinnamon's
two-weight Hardy inequality \cite[Theorem~7.1(1)]{Sinnamon1994}
applied to the atomic measures
\[
   \mu=\sum_{k=1}^{\infty}W_k^{1-p'}\delta_{-k},
   \qquad
   \nu=\sum_{k=1}^{\infty}U_{k-1}\delta_{-k}.
\]

\begin{lemma}
	\label{prop:Copson}
	Let \(1<p\leq q<\infty\), let \(U=(U_n)_{n\geq0}\) be nonnegative,
and let \(W=(W_k)_{k\geq0}\) be strictly positive. For each finitely
supported sequence \(x=(x_k)_{k\geq0}\), set
\[
  Rx(n)=\sum_{k=n+1}^{\infty}x_k,\qquad n\geq0.
\]
The inequality
	\begin{equation*}\label{eq:Copson-inequality}
		\left(
		\sum_{n=0}^{\infty}
		|\mathsf Rx(n)|^qU_n
		\right)^{1/q}
		\leq
		C
		\left(
		\sum_{k=0}^{\infty}|x_k|^pW_k
		\right)^{1/p}
	\end{equation*}
holds for all such \(x\) with a  constant \(C\) if and only if
	\begin{equation*}\label{eq:Copson-condition}
		\mathcal{M}_{p,q}(U,W)
		:=
		\sup_{m\geq0}
		\left(
		\sum_{n=0}^{m}U_n
		\right)^{1/q}
		\left(
		\sum_{k=m+1}^{\infty}W_k^{1-p'}
		\right)^{1/p'}
		<\infty.
	\end{equation*}
	Moreover,
	\[
	C\asymp 	\mathcal{M}_{p,q}(U,W).
	\]
\end{lemma}

\section{Proofs of the main results}
\label{sec:main}

For a nonnegative sequence \(x=(x_k)\), put
\[
 Kx(n)=\sum_{k\ge0}\frac{x_k}{n+k+1},\qquad
 Px(n)=\frac1{n+1}\sum_{k=0}^n x_k,\qquad
 Qx(n)=\sum_{k>n}\frac{x_k}{k+1}.
\]

We now decompose the Hilbert kernel into two triangular parts.

\begin{lemma}
	\label{lem:decomposition}
	Let \(x=(x_k)_{k\geq0}\) be a nonnegative sequence, then  
	\begin{equation}\label{eq:decomposition}
		\frac12\big(Px(n)+Qx(n)\big)
		\leq
		\mathcal Kx(n)
		\leq
		Px(n)+Qx(n)
	\end{equation}
	for every \(n\geq0\).
\end{lemma}

\begin{proof}
	Split the defining sum at \(k=n\):
	\[
	\mathcal Kx(n)
	=
	\sum_{k=0}^{n}\frac{x_k}{n+k+1}
	+
	\sum_{k=n+1}^{\infty}\frac{x_k}{n+k+1}.
	\]
	
	If \(0\leq k\leq n\), then
	\[
	n+1
	\leq
	n+k+1
	\leq
	2n+1
	\leq
	2(n+1).
	\]
	Consequently,
	\[
	\frac{1}{2(n+1)}
	\leq
	\frac{1}{n+k+1}
	\leq
	\frac{1}{n+1}.
	\]
	It follows that
	\[
	\frac{1}{2(n+1)}
	\sum_{k=0}^{n}x_k
	\leq
	\sum_{k=0}^{n}\frac{x_k}{n+k+1}
	\leq
	\frac{1}{n+1}\sum_{k=0}^{n}x_k.
	\]
	
	If \(k\geq n+1\), then
	\[
	k+1
	\leq
	n+k+1
	\leq
	2(k+1).
	\]
	Hence
	\[
	\frac{1}{2(k+1)}
	\leq
	\frac{1}{n+k+1}
	\leq
	\frac{1}{k+1}.
	\]
	Therefore,
	\[
	\frac12
	\sum_{k=n+1}^{\infty}\frac{x_k}{k+1}
	\leq
	\sum_{k=n+1}^{\infty}\frac{x_k}{n+k+1}
	\leq
	\sum_{k=n+1}^{\infty}\frac{x_k}{k+1}.
	\]
	Adding the two estimates proves \eqref{eq:decomposition}.
\end{proof}

\begin{remark}
	For a complex sequence \(a=(a_k)_{k=0}^{\infty}\), the triangle inequality gives
	\[
	\left|
	\sum_{k=0}^{\infty}\frac{a_k}{n+k+1}
	\right|
	\leq
	\mathcal K(|a|)(n).
	\]
	Thus Lemma~\ref{lem:decomposition} provides an upper estimate for arbitrary complex sequences.
\end{remark}

\subsection{The case \texorpdfstring{\(1<p\leq q<\infty\)}{1 < p <= q < infinity}}

\begin{proof}[Proof of Theorem~\ref{thm:main}]
	We first prove the sufficiency. Assume that both testing conditions
\eqref{eq:A-def} and \eqref{eq:B-def} are finite, and set
	\begin{equation}\label{eq:u-def}
		u_n
		=
		(n+1)^q|b_{n+1}|^qv_n,
		\qquad n\geq0.
	\end{equation}
	Let $f(z)=\sum_{k=0}^{\infty}a_kz^k \in \ell^{p}_{A}(w)$. For constant \(g\), the
integral gives the zero operator. If \(g\) is nonconstant,  Lemma \ref{cor:B-implies-series} shows that \eqref{eq:Hg-series-form}
holds for every \(f\in\ell_A^p(w)\).  Hence
\[
 \|\hg f\|_{\ell_A^q(v)}^q
 =\sum_{n=0}^{\infty}\left|\sum_{k=0}^{\infty}
          \frac{a_k}{n+k+1}\right|^q u_n
 \le\sum_{n=0}^{\infty}\left(\sum_{k=0}^{\infty}
          \frac{|a_k|}{n+k+1}\right)^q u_n .
\]
By Lemma~\ref{lem:decomposition}  we have 
	\[
	\sum_{k=0}^{\infty}\frac{|a_k|}{n+k+1}
	\leq
	P(|a|)(n)+Q(|a|)(n).
	\]
For the first term, 	
\[
 \|P(|a|)\|_{\ell^q(u)}^q=
 \sum_{n=0}^{\infty}\left(\sum_{k=0}^{n}|a_k|\right)^q
                              \frac{u_n}{(n+1)^q}.
\]
	By \eqref{eq:u-def}, \(u_n/(n+1)^q=|b_{n+1}|^qv_n\).  Thus the testing quantity in  Lemma~\ref{prop:Hardy},   with \(U_n=|b_{n+1}|^qv_n\) and \(W_k=w_k\),
is precisely \(\mathcal A_{p,q}(g;w,v)\), since \(1-p'=-1/(p-1)\). 
	Therefore,
	\begin{equation}\label{eq:P-bound}
		\|P(|a|)\|_{\ell^q(u)}
		\lesssim
		\mathcal A_{p,q}(g;w,v)
		\|a\|_{\ell^p(w)}.
	\end{equation}

For the Copson part $Q(|a|)$. Let \(c_k=|a_k|/(k+1)\) and
\(W_k=(k+1)^p w_k\). Then
\[
   Q(|a|)(n)=\sum_{k=n+1}^{\infty}c_k=\mathsf Rc(n),
   \qquad
   \|c\|_{\ell^p(W)}=\|a\|_{\ell^p(w)}.
\]
Since \(W_k^{1-p'}=(k+1)^{-p'}w_k^{-1/(p-1)}\), the definition
of \(u_n\) in \eqref{eq:u-def} gives
	$\mathcal{M}_{p,q}(u,W)=\mathcal B_{p,q}(g;w,v)$.
For \(N\geq0\), let \(c^{(N)}=(c_0,\ldots,c_N,0,\ldots)\).
Since \(c_k\geq0\), we have \(Rc^{(N)}(n)\rightarrow Q(|a|)(n)\)
as \(N\to\infty\). Applying Lemma~\ref{prop:Copson} to \(c^{(N)}\)
and passing to the limit by monotone convergence, we obtain
\begin{equation}\label{eq:Q-bound}
   \|Q(|a|)\|_{\ell^q(u)}
   \lesssim \mathcal B_{p,q}(g;w,v)\,\|a\|_{\ell^p(w)}.
\end{equation}

The triangle inequality, \eqref{eq:P-bound} and \eqref{eq:Q-bound} imply
\[
	\begin{split}
	\|\hg f\|_{\ell_A^q(v)}
 & \leq
		\|P(|a|)\|_{\ell^q(u)}
		+
		\|Q(|a|)\|_{\ell^q(u)}\\
	&\lesssim
	\big(
	\mathcal A_{p,q}(g;w,v)
	+
	\mathcal B_{p,q}(g;w,v)
	\big)
	\|f\|_{\ell_A^p(w)}.
	\end{split}
	\]
	This gives the upper estimate in \eqref{eq:norm-equivalence}. 

Conversely, suppose that \(\hg:\ell_A^p(w)\to\ell_A^q(v)\) is bounded.
For \(m\geq0\), set
\[
   S_m=\sum_{k=0}^{m}w_k^{1-p'},
   \qquad
   f_m(z)=S_m^{-1/p}\sum_{k=0}^{m}w_k^{1-p'}z^k.
\]
Then \(\|f_m\|_{\ell_A^p(w)}=1\). For \(n\geq m\) and \(k\leq m\),
we have \(n+k+1\leq 2(n+1)\). Since the coefficients of \(f_m\)
are nonnegative, \eqref{eq:coefficient-intro} gives
\[
   |\widehat{\hg f_m}(n)|
   \geq \tfrac12 |b_{n+1}|S_m^{1/p'},\qquad n\geq m.
\]
This implies that
\[
   S_m^{1/p'}
   \left(\sum_{n=m}^{\infty}|b_{n+1}|^qv_n\right)^{1/q}
   \leq 2\|\hg f_m\|_{\ell_A^q(v)}
   \leq 2\|\hg\|.
\]
Taking the supremum over \(m\) yields
\(\mathcal A_{p,q}(g;w,v)\leq 2\|\hg\|\).

For the second condition, fix \(N>m\) and set
\[
   T_{m,N}=\sum_{k=m+1}^{N}\frac{w_k^{1-p'}}{(k+1)^{p'}},
   \qquad
   h_{m,N}(z)=T_{m,N}^{-1/p}
      \sum_{k=m+1}^{N}\bigl((k+1)w_k\bigr)^{1-p'}z^k.
\]
Again \(\|h_{m,N}\|_{\ell_A^p(w)}=1\). For \(n\leq m<k\),
we have \(n+k+1\leq 2(k+1)\), so \eqref{eq:coefficient-intro} gives
\[
   |\widehat{\hg h_{m,N}}(n)|
   \geq \tfrac12(n+1)|b_{n+1}|T_{m,N}^{1/p'},
   \qquad 0\leq n\leq m.
\]
Restricting the norm $\|\hg h_{m,N}\|_{\ell_A^q(v)}$ to \(n\leq m\), we  have
\[
   \left(\sum_{n=0}^{m}(n+1)^q|b_{n+1}|^qv_n\right)^{1/q}
   T_{m,N}^{1/p'}\leq 2 \|\hg h_{m,N}\|_{\ell_A^q(v)}
   \leq 2\|\hg\|.
\]
Letting \(N\to\infty\) and taking the supremum over \(m\) gives
\(\mathcal B_{p,q}(g;w,v)\leq 2\|\hg\|\).
Together with the upper estimate, this proves
\eqref{eq:norm-equivalence}.
\end{proof}

\begin{remark}
The two conditions in Theorem~\ref{thm:main} control distinct parts of
the Hilbert matrix. Their independence is already visible for the
classical symbol \(g(z)=-\log(1-z)\). Take \(p=q=2\) and
\(w_n=v_n=(n+1)^s\). For \(s=-1\) the first test is finite, since
\[
 \sup_{m\ge0}\left(\sum_{j=1}^{m+1}j\right)
                \left(\sum_{j=m+1}^{\infty}j^{-3}\right)<\infty,
\]
while the second contains a divergent harmonic tail. For \(s=1\)
the first test contains a harmonic tail and the second is finite. Hence neither condition in
Theorem~\ref{thm:main} can be omitted.
\end{remark}

\subsection{The case  \texorpdfstring{\(p=1\)}{p=1}}

\begin{proof}[Proof of Theorem~\ref{thm:p1}]
For \(k\geq0\), let $e_k(z)=z^k$.
Then
\[
\|e_k\|_{\ell_A^1(w)}=w_k.
\]
Applying  \eqref{eq:coefficient-intro} to \(e_k\), we obtain,
\[
\hg e_k(z)
=
\sum_{n=0}^{\infty}
\frac{(n+1)b_{n+1}}{n+k+1}z^n.
\]
Suppose first that \(\hg\) is bounded. Applying \(\hg\) to the monomial \(e_k\), we obtain
	\[
	\begin{split}
		\|\hg e_k\|_{\ell_A^q(v)}
		&=
		\left(
		\sum_{n=0}^{\infty}
		\left|
		\frac{(n+1)b_{n+1}}{n+k+1}
		\right|^qv_n
		\right)^{1/q}
		\\
		&=
		\left(
		\sum_{n=0}^{\infty}
		\frac{
			(n+1)^q|b_{n+1}|^qv_n
		}{
			(n+k+1)^q
		}
		\right)^{1/q}.
	\end{split}
	\]
	Since $	\|e_k\|_{\ell_A^1(w)}=w_k$,
	the boundedness of  \(\hg\)   shows that 
	\[
	\frac{1}{w_k}
	\left(
	\sum_{n=0}^{\infty}
	\frac{
		(n+1)^q|b_{n+1}|^qv_n
	}{
		(n+k+1)^q
	}
	\right)^{1/q}
	\leq
	\|\hg\|.
	\]
	Taking the supremum over \(k\) yields
	\[
	\mathcal C_{1,q}(g;w,v)
	\leq
	\|\hg\|.
	\]

Conversely, suppose that \(\mathcal C_{1,q}(g;w,v)<\infty\).
If \(g\) is nonconstant, then it follows from Lemma \ref{cor:B-implies-series}  that \eqref{eq:Hg-series-form} holds for $f\in \ell^{1}_{A}(w)$.  
 Hence
\(\hg f=\sum_{k=0}^{\infty}a_k \hg e_k\), with uniform convergence
on \(|z|\leq r\). 
By the definition of the norm  $||\cdot||_{\ell^{q}_{A}(v)}$,
\[
   \frac{\|\hg e_k\|_{\ell_A^q(v)}}{w_k}
   =\frac{1}{w_k}
    \left(\sum_{n=0}^{\infty}
       \frac{(n+1)^q|b_{n+1}|^qv_n}{(n+k+1)^q}
    \right)^{1/q}.
\]
The right-hand side is the quantity whose supremum over \(k\) defines
\(\mathcal C_{1,q}(g;w,v)\) in \eqref{eq:p1-condition}. Thus
\(\|\hg e_k\|_{\ell_A^q(v)}\leq \mathcal C_{1,q}(g;w,v) w_k\) for every \(k\geq0\).
By Minkowski's
inequality  we have 
\[
   \|\hg f\|_{\ell_A^q(v)}
   \leq \sum_{k=0}^{\infty}|a_k|\,\|\hg e_k\|_{\ell_A^q(v)}
   \leq C_{1,q}(g;w,v)\sum_{k=0}^{\infty}|a_k|w_k
   = C_{1,q}(g;w,v)\|f\|_{\ell_A^1(w)}.
\]
This proves boundedness. Together with the lower bound obtained
by testing on the monomials \(e_k\), it yields \eqref{eq:p1-norm}. \end{proof}

The  condition \eqref{eq:p1-condition} can be divided into a lower-index and an upper-index part.

\begin{corollary}
	\label{cor:p1-split}
	Under the assumptions of Theorem~\ref{thm:p1},
	the operator \(\hg:\ell_A^1(w)\to\ell_A^q(v)\) is bounded if and only if
	\begin{equation*}\label{eq:p1-split}
		\begin{split}
			\sup_{k\geq0}\frac{1}{w_k}
			\Bigg[
			&
			\frac{1}{k+1}
			\left(
			\sum_{n=0}^{k-1}
			(n+1)^q|b_{n+1}|^qv_n
			\right)^{1/q}+
			\left(
			\sum_{n=k}^{\infty}
			|b_{n+1}|^qv_n
			\right)^{1/q}
			\Bigg]
			<\infty,
		\end{split}
	\end{equation*}
	where the first sum is interpreted as zero when \(k=0\).
\end{corollary}

\begin{proof}
	For \(0\leq n<k\), we have
	$
	k+1
	\leq
	n+k+1
	\leq
	2(k+1),
	$
	and hence
	\[
	\frac{1}{2(k+1)}
	\leq
	\frac{1}{n+k+1}
	\leq
	\frac{1}{k+1}.
	\]
	Therefore,
	\[
	\sum_{n=0}^{k-1}
	\frac{(n+1)^q|b_{n+1}|^qv_n}{(n+k+1)^q}
	\asymp
	\frac{1}{(k+1)^q}
	\sum_{n=0}^{k-1}
	(n+1)^q|b_{n+1}|^qv_n.
	\]
	
	For \(n\geq k\), we have
$
	n+1
	\leq
	n+k+1
	\leq
	2(n+1),
$
	and hence
	\[
	\frac{1}{2(n+1)}
	\leq
	\frac{1}{n+k+1}
	\leq
	\frac{1}{n+1}.
	\]
	It follows that
	\[
	\sum_{n=k}^{\infty}
	\frac{(n+1)^q|b_{n+1}|^qv_n}{(n+k+1)^q}
	\asymp
	\sum_{n=k}^{\infty}|b_{n+1}|^qv_n.
	\]
	Finally, for nonnegative \(X,Y\),
	\[
	(X+Y)^{1/q}
	\asymp
	X^{1/q}+Y^{1/q},
	\]
	with constants depending only on \(q\). Combining these estimates proves the result.
\end{proof}

\subsection{The case \texorpdfstring{\(1\leq q<p<\infty\)}{1 \leq q < p}}
\label{subsec:lower-proof}

\begin{proof}[Proof of Theorem~\ref{thm:lower}]
By \eqref{eq:coefficient-intro}, replacing the Taylor coefficients of a
polynomial by their absolute values can only increase the modulus of
each coefficient of \(\hg f\). It therefore suffices to consider
polynomials \(f(z)=\sum_k a_kz^k\) with \(a_k\ge0\). For such \(f\),
Lemma~\ref{lem:decomposition} gives
\begin{equation}\label{eq:lower-triangles}
 \bigl|\widehat{\hg f}(n)\bigr|
 \asymp
 |b_{n+1}|\sum_{k=0}^{n}a_k
 +(n+1)|b_{n+1}|\sum_{k>n}\frac{a_k}{k+1}.
\end{equation}
By positivity and the triangle inequality, the norm of \(\hg\) on
polynomials is comparable to the sum of the operator norms of the two
terms on the right.

Suppose first that \(1<q<p\). On \(\{0,\ldots,N\}\), let \(Sx(n)=\sum_{k=0}^n x_k\). For \(W_k>0\)
and \(U_n\ge0\), the discrete form of Sinnamon's Hardy inequality
\cite[Theorem~7.1(2)]{Sinnamon1994} gives
\[
 \|S\|_{\ell^p(W)\to\ell^q(U)}
 \asymp_{p,q}
 \left[
   \sum_{m=0}^{N} W_m^{1-p'}
   \left(\sum_{n=m}^{N}U_n\right)^{r/q}
   \left(\sum_{k=0}^{m}W_k^{1-p'}\right)^{r/q'}
 \right]^{1/r},
 \qquad \frac1r=\frac1q-\frac1p .
\]
For the first term in \eqref{eq:lower-triangles}, take \(W_k=w_k\)
and \(U_n=|b_{n+1}|^qv_n\). Since \(1-p'=-1/(p-1)\), monotone
convergence as \(N\to\infty\) shows that its norm is comparable to
\(\mathcal D_{p,q}(g;w,v)\) in \eqref{eq:lower-A}.

 For the second term, put \(x_k=a_k/(k+1)\). The
weights are then \(W_k=(k+1)^p w_k\) and
\(U_n=(n+1)^q|b_{n+1}|^qv_n\), respectively. Restrict  $W_k$
to \(1\le k\le N\) and $U_n$ to \(0\le n<N\). Reversing the
indices by setting \(i=N-k\) and \(j=N-1-n\) turns \(k>n\) into
\(i\le j\), so the same Hardy inequality applies. At the original
input index \(m\), its two weight sums are
\[
 \sum_{n=0}^{m-1}(n+1)^q|b_{n+1}|^qv_n
 \qquad\text{and}\qquad
 \sum_{k=m}^{N}\frac{w_k^{-1/(p-1)}}{(k+1)^{p'}},
 \qquad 1\le m\le N .
\]
The outer factor is \(W_m^{1-p'}=w_m^{-1/(p-1)}/(m+1)^{p'}\).
Letting \(N\to\infty\) gives the quantity
\(\mathcal E_{p,q}(g;w,v)\) in \eqref{eq:lower-B}.

The preceding estimates show that the norm of \(\hg\) on polynomials
is comparable to
\(\mathcal D_{p,q}(g;w,v)+\mathcal E_{p,q}(g;w,v)\).
For \(f(z)=\sum_{k\ge0}a_kz^k\in\ell_A^p(w)\), its Taylor polynomials
\(f_N(z)=\sum_{k=0}^N a_kz^k\) satisfy
\[
 \|f-f_N\|_{\ell_A^p(w)}^p
 =\sum_{k>N}|a_k|^p w_k\longrightarrow0.
\]
Since \(\ell_A^q(v)\) is complete, \(\hg\) extends uniquely to a
bounded operator if and only if both testing quantities are finite.
The extension has the same norm as its restriction to polynomials,
which proves \eqref{eq:lower-norm}.

For nonconstant \(g\), Lemma~\ref{cor:B-implies-series} identifies
the bounded extension with the integral in \eqref{eq:def-Hg}.
A constant symbol gives the zero operator.
Finally, the weighted coefficient maps identify \(\ell_A^p(w)\) and
\(\ell_A^q(v)\) isometrically with \(\ell^p\) and \(\ell^q\),
respectively. Since \(q<p\), Pitt's theorem \cite{Pitt1936} implies
that every bounded operator from \(\ell^p\) to \(\ell^q\) is compact.
Hence boundedness and compactness of \(\hg\) are equivalent.

Consider now \(q=1\). We claim that
\[
 \|\hg\|_{\ell_A^p(w)\to\ell_A^1(v)}
 =\left(\sum_{k=0}^{\infty}w_k^{1-p'}c_k^{p'}\right)^{1/p'},
 \qquad
 c_k=\sum_{n=0}^{\infty}\frac{(n+1)|b_{n+1}|v_n}{n+k+1}.
\]
Indeed, for a polynomial \(f(z)=\sum_{k=0}^Na_kz^k\), the coefficient
formula gives
\[
 \|\hg f\|_{\ell_A^1(v)}\le\sum_{k=0}^N|a_k|c_k,
\]
with equality for nonnegative coefficients. Taking the supremum over polynomials
of norm at most one and applying weighted \(\ell^p\) duality proves the claim.
Splitting the sum at \(n=k\) gives
\[
 c_k\asymp \sum_{n=k}^{\infty}|b_{n+1}|v_n
       +\frac1{k+1}\sum_{n=0}^{k-1}(n+1)|b_{n+1}|v_n .
\]
The weighted \(\ell^{p'}(w^{1-p'})\)-norms of these two terms are
\(\mathcal D_{p,1}(g;w,v)\) and \(\mathcal E_{p,1}(g;w,v)\), respectively.
This proves \eqref{eq:lower-norm} at \(q=1\). If \(b_{j+1}\ne0\), then
\(c_k\ge |b_{j+1}|v_j/(k+1)\), so boundedness implies
\(\mathfrak S_p(w)<\infty\) and Proposition~\ref{prop:series-representation}
gives the integral representation. For the Taylor projection \(P_Nf=\sum_{k=0}^{N}a_kz^k\), the same
norm formula gives
\(\|\hg-\hg P_N\|^{p'}=\sum_{k>N}w_k^{1-p'}c_k^{p'}\to0\)
when \(\hg\) is bounded. Thus \(\hg\) is a limit of finite-rank operators.
\end{proof}

\section{Power weights and a dyadic characterization}
\label{sec:power}

In this section, we specialize our main results to power weights. Let
\begin{equation*}\label{eq:power-weights}
	w_n\asymp(n+1)^\alpha,
	\qquad
	v_n\asymp(n+1)^\beta.
\end{equation*}

\subsection{Power  weights when $1< p\leq q<\infty$}
\begin{lemma}
	\label{lem:power-sums}
	Let \(1<p<\infty\) and assume \(-1<\alpha<p-1\). Then
	\begin{equation}\label{eq:power-prefix}
		\left(
		\sum_{k=0}^{m}
		(k+1)^{-\frac{\alpha}{p-1}}
		\right)^{1/p'}
		\asymp
		(m+1)^{\frac{1}{p'}-\frac{\alpha}{p}}
	\end{equation}
	and
	\begin{equation}\label{eq:power-tail}
		\left(
		\sum_{k=m+1}^{\infty}
		(k+1)^{-p'-\frac{\alpha}{p-1}}
		\right)^{1/p'}
		\asymp
		(m+1)^{-\frac{\alpha+1}{p}}.
	\end{equation}
\end{lemma}

\begin{proof}
Set \(s=-\alpha/(p-1)\) and \(t=-(p+\alpha)/(p-1)\). Since
\(-1<\alpha<p-1\), we have \(s>-1\) and \(t<-1\). For \(k\geq1\)
and \(x\in[k,k+1]\), we have \((k+1)/2\leq x\leq k+1\). Hence,
for each fixed \(\sigma\in\mathbb R\),
\[
   \int_k^{k+1}x^\sigma\,dx\asymp(k+1)^\sigma,
\]
with comparison constants independent of \(k\).

For the first sum, the term \(k=0\) is also comparable to
\(\int_0^1 x^s\,dx=1/(s+1)\). Summing the above estimates over
\(0\leq k\leq m\), we obtain
\[
   \sum_{k=0}^{m}(k+1)^s
   \asymp \int_0^{m+1}x^s\,dx
   =\frac{(m+1)^{s+1}}{s+1}
   \asymp (m+1)^{(p-1-\alpha)/(p-1)}.
\]
For the tail sum, summing over \(k\geq m+1\) and using \(t<-1\)
gives
\[
   \sum_{k=m+1}^{\infty}(k+1)^t
   \asymp \int_{m+1}^{\infty}x^t\,dx
   =\frac{(m+1)^{t+1}}{-t-1}
   \asymp (m+1)^{-(\alpha+1)/(p-1)}.
\]
Taking the \(1/p'\) power in both estimates and using
\((p-1)p'=p\) yields \eqref{eq:power-prefix}
and \eqref{eq:power-tail}.
\end{proof}

\begin{remark}
For \(\alpha<p-1\), the partial sum
\(\sum_{k=0}^m(k+1)^{-\alpha/(p-1)}\) grows like
\((m+1)^{1-\alpha/(p-1)}\). At \(\alpha=p-1\), it grows like
\(\log(m+2)\). The tail sum in \eqref{eq:power-tail} converges
precisely when \(\alpha>-1\), since this is equivalent to
\((p+\alpha)/(p-1)>1\).
\end{remark}

Let 
\[
\gamma
=
\frac{1}{p'}-\frac{\alpha}{p}
=
\frac{p-1-\alpha}{p}
\]
and
\[
\delta=\frac{\alpha+1}{p}.
\]
Under the condition \(-1<\alpha<p-1\),
\[
\gamma>0,
\qquad
\delta>0,
\qquad
\gamma+\delta=1.
\]

For \(N\geq1\), define the dyadic block quantity
\begin{equation}\label{eq:dyadic-D}
	\begin{split}
		\mathcal{T}_{\alpha,\beta}^{p,q}(g)
		:=
		|b_1|
		+
		\sup_{N\geq1}
		N^\gamma
		\left(
		\sum_{n=N}^{2N-1}
		|b_{n+1}|^q(n+1)^\beta
		\right)^{1/q}.
	\end{split}
\end{equation}

\begin{theorem}
	\label{thm:power}
	Let $1<p\leq q<\infty$, $-1<\alpha<p-1$ and $\beta \in \mathbb{R}$.
	Suppose 
	$
	w_n\asymp(n+1)^\alpha$,
	and 
	$v_n\asymp(n+1)^\beta$.
	Then $\hg:\ell_A^p(w)\longrightarrow\ell_A^q(v)$
	is bounded if and only if
	\begin{equation*}\label{eq:dyadic-condition}
		\mathcal{T}_{\alpha,\beta}^{p,q}(g)<\infty.
	\end{equation*}
	Moreover,
	\[
	\|\hg\|_{\ell_A^p(w)\to\ell_A^q(v)}
	\asymp
	\mathcal{T}_{\alpha,\beta}^{p,q}(g).
	\]
\end{theorem}

\begin{proof}
	By Lemma~\ref{lem:power-sums}, the condition
	\(\mathcal A_{p,q}(g;w,v)<\infty\) is equivalent to
	\begin{equation}\label{eq:A-power}
		\sup_{m\geq1}
		m^\gamma
		\left(
		\sum_{n=m}^{\infty}
		|b_{n+1}|^q(n+1)^\beta
		\right)^{1/q}
		<\infty,
	\end{equation}
	together with the harmless finite condition involving \(b_1\).
	
	Similarly, \(\mathcal B_{p,q}(g;w,v)<\infty\) is equivalent to
	\begin{equation}\label{eq:B-power}
		\sup_{m\geq1}
		m^{-\delta}
		\left(
		\sum_{n=0}^{m}
		(n+1)^{q+\beta}|b_{n+1}|^q
		\right)^{1/q}
		<\infty.
	\end{equation}
	
	We show that the dyadic quantity in \eqref{eq:dyadic-D} is equivalent to the simultaneous validity of \eqref{eq:A-power} and \eqref{eq:B-power}.
	
	First suppose that \eqref{eq:A-power} holds. Since
	\[
	\sum_{n=N}^{2N-1}
	|b_{n+1}|^q(n+1)^\beta
	\leq
	\sum_{n=N}^{\infty}
	|b_{n+1}|^q(n+1)^\beta,
	\]
	we immediately obtain
	\[
	N^\gamma
	\left(
	\sum_{n=N}^{2N-1}
	|b_{n+1}|^q(n+1)^\beta
	\right)^{1/q}
	\lesssim \mathcal A_{p,q}(g;w,v).
	\]
	Thus
	\[
	\mathcal{T}_{\alpha,\beta}^{p,q}(g)<\infty.
	\]
	
	Conversely, suppose that
	\[
	T:=\mathcal{T}_{\alpha,\beta}^{p,q}(g)<\infty.
	\]
	For \(m\geq1\), split the tail into dyadic blocks:
	\[
	[m,\infty)
	=
	\bigcup_{j=0}^{\infty}
	[2^jm,2^{j+1}m).
	\]
	For each \(j\geq0\), the dyadic condition gives
	\[
	\sum_{n=2^jm}^{2^{j+1}m-1}
	|b_{n+1}|^q(n+1)^\beta
	\leq
	T^q(2^jm)^{-q\gamma}.
	\]
	Therefore,
	\[
	\begin{split}
		\sum_{n=m}^{\infty}
		|b_{n+1}|^q(n+1)^\beta
		\leq
		T^q
		\sum_{j=0}^{\infty}
		(2^jm)^{-q\gamma}
		=
		T^qm^{-q\gamma}
		\sum_{j=0}^{\infty}2^{-jq\gamma}.
	\end{split}
	\]
	Since \(\gamma>0\), the geometric series converges. Hence
	\[
	m^\gamma
	\left(
	\sum_{n=m}^{\infty}
	|b_{n+1}|^q(n+1)^\beta
	\right)^{1/q}
	\lesssim T.
	\]
	This proves \eqref{eq:A-power}.
	
	It remains to prove \eqref{eq:B-power}. Fix \(m\geq1\), and divide
	\(\{1,\ldots,m\}\) into descending dyadic blocks. Up to changes of absolute constants, we may write
	\[
	\{1,\ldots,m\}
	\subset
	\bigcup_{j=0}^{\infty}
	\left[
	2^{-j-1}m,2^{-j}m
	\right].
	\]
	On a block where \(n\asymp N\), we have
	\[
	(n+1)^q\asymp N^q.
	\]
	The dyadic condition therefore implies
	\[
	\begin{split}
		\sum_{n=N}^{2N-1}
		(n+1)^{q+\beta}|b_{n+1}|^q
		&\lesssim
		N^q
		\sum_{n=N}^{2N-1}
		(n+1)^\beta|b_{n+1}|^q
		\\
		&\lesssim
		T^qN^{q-q\gamma}
		\\
		&=
		T^qN^{q\delta}.
	\end{split}
	\]
	Summing over the descending dyadic blocks gives
	\[
	\begin{split}
		\sum_{n=1}^{m}
		(n+1)^{q+\beta}|b_{n+1}|^q
		&\lesssim
		T^q
		\sum_{j=0}^{\infty}
		(2^{-j}m)^{q\delta}
		\\
		&=
		T^qm^{q\delta}
		\sum_{j=0}^{\infty}2^{-jq\delta}.
	\end{split}
	\]
	Since \(\delta>0\), the last geometric series converges. Consequently,
	\[
	m^{-\delta}
	\left(
	\sum_{n=0}^{m}
	(n+1)^{q+\beta}|b_{n+1}|^q
	\right)^{1/q}
	\lesssim T+|b_1|.
	\]
	This proves \eqref{eq:B-power}. Theorem~\ref{thm:main} now completes the proof.
\end{proof}

Taking \(\alpha=\beta=0\) in Theorem~\ref{thm:power} gives the following
unweighted criterion.
	
\begin{corollary}
	\label{cor:unweighted}
	Let	$1<p\leq q<\infty$  and $g(z)=\sum_{n=0}^{\infty}b_{n}z^{n}\in \hd$.
	Then
	$
	\hg:\ell_A^p\longrightarrow\ell_A^q
$
	is bounded if and only if
	\begin{equation}\label{eq:unweighted-condition}
		|b_1|
		+
		\sup_{N\geq1}
		N^{1/p'}
		\left(
		\sum_{n=N}^{2N-1}|b_{n+1}|^q
		\right)^{1/q}
		<\infty.
	\end{equation}
	Moreover, the expression in \eqref{eq:unweighted-condition} is comparable to the operator norm of \(\hg\).
\end{corollary}

Taking \(p=q=2\) in Theorem~\ref{thm:power} gives
\(\gamma=(1-\alpha)/2\). Since \((n+1)^\beta\asymp N^\beta\)
for \(N\leq n<2N\), squaring the block estimate yields the following
criterion.

\begin{corollary}\label{cor:hilbert-power-weights}
  Let \(-1<\alpha<1\) and \(\beta\in\mathbb R\). Suppose that
  \(w_n\asymp(n+1)^\alpha\) and \(v_n\asymp(n+1)^\beta\), and let
  \(g(z)=\sum_{n\geq0}b_nz^n\in H(\mathbb D)\).
  Then \(\hg:\ell_A^2(w)\to\ell_A^2(v)\) is bounded if and only if
  \begin{equation}\label{eq:hilbert-power-block}
    |b_1|^2+\sup_{N\geq1}N^{1+\beta-\alpha}
    \sum_{n=N}^{2N-1}|b_{n+1}|^2<\infty.
  \end{equation}
  The left-hand side of \eqref{eq:hilbert-power-block} is comparable
  to \(\|\hg\|_{\ell_A^2(w)\to\ell_A^2(v)}^2\).
\end{corollary}

\begin{remark}
In the notation of \cite{Tang2026Dirichlet}, the coefficient weights
\((n+1)^\alpha\) and \((n+1)^\beta\) correspond to the Dirichlet-type
spaces \(\mathcal D_{1-\alpha}^2\) and \(\mathcal D_{1-\beta}^2\),
respectively. Thus, for \(-1<\alpha<1\), Corollary~\ref{cor:hilbert-power-weights} recovers the
boundedness criterion in \cite[Theorem~2.4]{Tang2026Dirichlet} and
gives a two-sided estimate for the operator norm. At \(\alpha=1\),
Theorem~\ref{thm:main} yields the logarithmic tail criterion in
\cite[Theorem~2.18]{Tang2026Dirichlet}. For \(\alpha>1\), it yields
the weighted square-summability criterion in
\cite[Corollary~2.11]{Tang2026Dirichlet}, where boundedness and
compactness are  shown to be equivalent.
\end{remark}

At the upper endpoint \(\alpha=1\), the weight \(w_n=n+1\) gives
the classical Dirichlet space \(\mathcal D=\ell_A^2(w)\) with
equivalent norms. Applying Theorem~\ref{thm:main} to this weight
recovers the boundedness criterion of Galanopoulos and Girela
\cite[Theorem~1]{GalanopoulosGirela2025}.

\begin{corollary}\label{cor:classical-dirichlet}
  Let \(g(z)=\sum_{k=0}^{\infty}b_kz^k\in H(\mathbb D)\). Then
  \(\hg:\mathcal D\to\mathcal D\) is bounded if and only if
  \[
    Q(g):=\sup_{N\geq1}\log(N+1)
    \sum_{k=N}^{\infty}k|b_k|^2<\infty.
  \]
  In this case, \(\|\hg\|_{\mathcal D\to\mathcal D}^2\asymp Q(g)\).
\end{corollary}

\begin{proof}
  Take \(p=q=2\) and \(w_n=v_n=n+1\). Writing \(N=m+1\) in
  \eqref{eq:A-def} and using \(\sum_{j=1}^{N}j^{-1}\asymp\log(N+1)\),
  we obtain
  \[
    \mathcal A_{2,2}(g;w,v)^2
    =\sup_{N\geq1}
      \left(\sum_{j=1}^{N}\frac1j\right)
      \sum_{k=N}^{\infty}k|b_k|^2
    \asymp Q(g).
  \]
  For the second test, \(\sum_{j>N}j^{-3}\leq 1/(2N^2)\) and
  \eqref{eq:B-def} give
  \[
    \mathcal B_{2,2}(g;w,v)^2
    \leq \sup_{N\geq1}\frac{1}{2N^2}\sum_{k=1}^{N}k^3|b_k|^2
    \leq \frac12\sum_{k=1}^{\infty}k|b_k|^2
    \leq \frac12\mathcal A_{2,2}(g;w,v)^2,
  \]
  where the last inequality follows by taking \(N=1\) in the first
  test. Theorem~\ref{thm:main} now gives both assertions.
\end{proof}

For \(1<p<\infty\), let \(HL(p)=\ell_A^p(w)\), where
\(w_n=(n+1)^{p-2}\). Taking \(q=p\) and \(\alpha=\beta=p-2\)
in Theorem~\ref{thm:power} gives \(\gamma=1/p\).
Since \(n+1\asymp N\) on \(N\leq n<2N\), the power of \(N\)
in the unweighted block condition is
\[
  \frac{1}{p}+\frac{p-2}{p}=\frac{1}{p'}.
\]

\begin{corollary}\label{cor:hardy-littlewood}
  Let \(1<p<\infty\) and \(g(z)=\sum_{n\geq0}b_nz^n\in H(\mathbb D)\).
  Then \(\hg:HL(p)\to HL(p)\) is bounded if and only if
  \begin{equation*}\label{eq:hl-block-condition}
    |b_1|+\sup_{N\geq1} N^{1/p'}
    \left(\sum_{n=N}^{2N-1}|b_{n+1}|^p\right)^{1/p}<\infty.
  \end{equation*}
In particular, the classical Hilbert operator $\mathcal{H}:HL(p)\rightarrow HL(p)$ is bounded.
\end{corollary}

\begin{corollary}
	\label{cor:unweighted-p1}
Let	$1\leq q<\infty$  and $g(z)=\sum_{n=0}^{\infty}b_{n}z^{n}\in \hd$
	Then  $	\hg:\ell_A^1\longrightarrow\ell_A^q$
	is bounded if and only if
	\[
	(b_{n+1})_{n\geq0}\in\ell^q.
	\]
	In fact,
	\[
	\|\hg\|_{\ell_A^1\to\ell_A^q}
	=
	\left(
	\sum_{n=0}^{\infty}|b_{n+1}|^q
	\right)^{1/q}.
	\]
\end{corollary}

\begin{proof}
	By Theorem~\ref{thm:p1},
	\[
 \|\hg\|_{\ell_A^1\to\ell_A^q}
	=
	\sup_{k\geq0}
	\left(
	\sum_{n=0}^{\infty}
	\left(
	\frac{n+1}{n+k+1}
	\right)^q
	|b_{n+1}|^q
	\right)^{1/q}.
	\]	
Since \((n+1)/(n+k+1)\) is nonincreasing in \(k\) for each \(n\geq0\),
the supremum  is attained
at \(k=0\). Hence \(\hg:\ell_A^1\to\ell_A^q\) is bounded if and only if
\((b_{n+1})_{n\geq0}\in\ell^q\), and in this case
\[
   \|\hg\|_{\ell_A^1\to\ell_A^q}
   =\left(\sum_{n=0}^{\infty}|b_{n+1}|^q\right)^{1/q}.
\]
\end{proof}

For \(\eta\in\mathbb R\), write
\[
  L_n=\log(n+3),\qquad
  w_n^{(\eta)}=\frac{L_n^\eta}{n+3},\qquad
  HL^p_{\eta,p-2}=\ell_A^p(w^{(\eta)}).
\]
Applying Theorem~\ref{thm:main} to these weights recovers the
following result of Norrbo \cite[Theorem~1.2]{Norrbo2026}.

\begin{corollary}\label{cor:norrbo-log-endpoint}
  Let \(1<p<\infty\) and \(\gamma,\beta\in\mathbb R\).
  The integral
  \[
    \mathcal Hf(z)=\int_0^1\frac{f(t)}{1-tz}\,dt,
    \qquad z\in\mathbb D,
  \]
  is well defined for every \(f\in HL^p_{\gamma,p-2}\) if and only if
  \(\gamma>p-1\). Under this condition,
  \[
    \mathcal H:HL^p_{\gamma,p-2}\longrightarrow HL^p_{\beta,p-2}
  \]
  is bounded if and only if \(\gamma-\beta\geq p\).
\end{corollary}

\begin{proof}
  By the integral test,
  \[
    \mathfrak S_p(w^{(\gamma)})^{p'}
    \asymp \sum_{n=0}^\infty \frac{1}{(n+3)L_n^{\gamma/(p-1)}}
    <\infty
    \quad\Longleftrightarrow\quad \gamma>p-1.
  \]
  Proposition~\ref{prop:series-representation} therefore gives absolute
  convergence when \(\gamma>p-1\). For \(\gamma\leq p-1\), take
  \(f(z)=\sum_{n\geq0}a_nz^n\) with \(a_n=1/(L_n\log(eL_n))\).
  Since \(L_n>1\),
  \[
    \sum_{n\geq0}a_n^p w_n^{(\gamma)}
    \leq \sum_{n\geq0}\frac{1}{(n+3)L_n(\log(eL_n))^p}<\infty.
  \]
  On the other hand, positivity of the coefficients and Tonelli's theorem give
  \[
    \int_0^1 f(t)\,dt=\sum_{n\geq0}\frac{a_n}{n+1}
    =\sum_{n\geq0}\frac{1}{(n+1)L_n\log(eL_n)}=\infty.
  \]
  Hence the defining integral diverges at \(z=0\).

  Now fix \(\gamma>p-1\) and take \(g(z)=-\log(1-z)\), so that
  \(\hg=\mathcal H\) and \(b_{n+1}=1/(n+1)\). Put
  \(w=w^{(\gamma)}\) and \(v=w^{(\beta)}\). For \(\beta>-1\),
  comparison with integrals in \eqref{eq:A-def} gives
  \[
    \mathcal A_{p,p}(g;w,v)
    \asymp \sup_{m\geq0}
      \big((m+3)^{-p}L_m^\beta\big)^{1/p}
      \big((m+3)^{p'}L_m^{-\gamma/(p-1)}\big)^{1/p'}
    =\sup_{m\geq0}L_m^{(\beta-\gamma)/p}.
  \]
  In \eqref{eq:B-def}, the substitution \(u=\log x\) in the
  corresponding integrals gives
  \[
    \mathcal B_{p,p}(g;w,v)
    \asymp \sup_{m\geq0}
      \big(L_m^{\beta+1}\big)^{1/p}
      \big(L_m^{1-\gamma/(p-1)}\big)^{1/p'}
    =\sup_{m\geq0}L_m^{(\beta+p-\gamma)/p}.
  \]
  At \(\beta=\gamma-p>-1\), both tests are finite, so
  Theorem~\ref{thm:main} gives boundedness. For every smaller \(\beta\),
  the same conclusion follows from \(w_n^{(\beta)}\leq w_n^{(\gamma-p)}\).
  For every larger \(\beta\), the second test diverges.
\end{proof}

\subsection{Power  weights when \texorpdfstring{\(1<q<p<\infty\)}{1 < q < p}}
\label{subsec:lower-power}
Assume throughout this subsection that \(1<q<p<\infty\),
\(1/r=1/q-1/p\), and \(w_k\asymp(k+1)^\alpha\). Let
\(g(z)=\sum_{n\ge0}b_nz^n\in H(\mathbb D)\). We first allow an
arbitrary target weight \(v\). By Theorem~\ref{thm:lower}, each
boundedness criterion below also characterizes compactness.

\begin{corollary}\label{cor:lower-dyadic}
Suppose that \(-1<\alpha<p-1\), set \(\gamma=(p-1-\alpha)/p\), and let
\(I_j=\{n\ge0:2^j\le n+1<2^{j+1}\}\) for \(j\ge0\). Then
\(\hg:\ell_A^p(w)\to\ell_A^q(v)\) is bounded if and only if
\begin{equation}\label{eq:lower-dyadic}
  \sum_{j=0}^\infty D_j^r<\infty,\qquad
  D_j=2^{j\gamma}
       \left(\sum_{n\in I_j}|b_{n+1}|^q v_n\right)^{1/q}.
\end{equation}
Moreover, \(\|\hg\|_{\ell_A^p(w)\to\ell_A^q(v)}
\asymp(\sum_{j\ge0}D_j^r)^{1/r}\), with comparison constants
depending only on \(p,q,\alpha\) and the comparability constants for \(w\).
\end{corollary}

\begin{proof}
Write \(\lambda_n=|b_{n+1}|^qv_n\). Since \(1+r/q'=r/p'\),
Lemma~\ref{lem:power-sums} reduces the tests in
\eqref{eq:lower-A} and \eqref{eq:lower-B} to
\[
\begin{aligned}
 \mathcal D_{p,q}(g;w,v)^r
 &\asymp \sum_{m=0}^\infty (m+1)^{r\gamma-1}
       \left(\sum_{n=m}^\infty \lambda_n\right)^{r/q},\\
 \mathcal E_{p,q}(g;w,v)^r
 &\asymp \sum_{m=1}^\infty (m+1)^{-r(1-\gamma)-1}
       \left(\sum_{n=0}^{m-1}(n+1)^q\lambda_n\right)^{r/q}.
\end{aligned}
\]

If \(m\in I_{j+1}\), then every \(n\in I_j\) satisfies \(n<m\).
Keeping only these terms in the second test and using
\(|I_{j+1}|=2^{j+1}\), we obtain
\[
 \mathcal E_{p,q}(g;w,v)^r
 \gtrsim \sum_{j\ge0}2^{-jr(1-\gamma)}
       \left(2^{jq}\sum_{n\in I_j}\lambda_n\right)^{r/q}
 =\sum_{j\ge0}D_j^r .
\]

For the upper bounds, group the outer sums by \(m\in I_j\). The tail
\(n\ge m\) meets only blocks \(I_i\) with \(i\ge j\), and the prefix
\(n<m\) meets only blocks with \(i\le j\). Since \(n+1\asymp2^i\)
on \(I_i\) and \(\sum_{n\in I_i}\lambda_n=2^{-iq\gamma}D_i^q\),
\[
\begin{aligned}
 \mathcal D_{p,q}(g;w,v)^r
 &\lesssim \sum_{j\ge0}
   \left(\sum_{i\ge j}2^{-q\gamma(i-j)}D_i^q\right)^{r/q},\\
 \mathcal E_{p,q}(g;w,v)^r
 &\lesssim \sum_{j\ge0}
   \left(\sum_{i=0}^{j}2^{-q(1-\gamma)(j-i)}D_i^q\right)^{r/q}.
\end{aligned}
\]
Because \(0<\gamma<1\), both geometric kernels are summable.
Young's convolution inequality on \(\ell^{r/q}\), with \(r/q>1\),
bounds each right-hand side by a constant times \(\sum_{j\ge0}D_j^r\).
Thus
\[
 \mathcal D_{p,q}(g;w,v)+\mathcal E_{p,q}(g;w,v)
 \asymp \left(\sum_{j\ge0}D_j^r\right)^{1/r}.
\]
Theorem~\ref{thm:lower} now gives the boundedness criterion and the
norm estimate.
\end{proof}

\begin{corollary}\label{cor:lower-critical}
For a general  weight \(v\), the  following statements hold.  for boundedness of
\(\hg:\ell_A^p(w)\to\ell_A^q(v)\).
\begin{enumerate}
\item If \(\alpha\le-1\), then \(\hg:\ell_A^p(w)\to\ell_A^q(v)\) is bounded if and only if
      \(g\) is constant.
\item If \(\alpha=p-1\), then \(\hg:\ell_A^p(w)\to\ell_A^q(v)\) is bounded if and only if
\begin{equation}\label{eq:lower-critical}
 \sum_{m=0}^{\infty}
 \frac{(\log(m+2))^{r/q'}}{m+1}
 \left(\sum_{n=m}^{\infty}|b_{n+1}|^qv_n\right)^{r/q}
 <\infty .
\end{equation}
The \(r\)-th root of this sum is comparable to \(\|\hg\|\).
\item If \(\alpha>p-1\), then \(\hg\) is bounded if and only if
 \(\sum_{n\ge0}|b_{n+1}|^qv_n<\infty\), and the \(q\)-th root
 of this sum is comparable to \(\|\hg\|\).
\end{enumerate}
\end{corollary}
\begin{proof}
For nonconstant \(g\), Lemma~\ref{cor:B-implies-series} and
Theorem~\ref{thm:lower} show that boundedness implies
\[
 \mathfrak S_p(w)^{p'}=
 \sum_{k=0}^{\infty}\frac{w_k^{-1/(p-1)}}{(k+1)^{p'}}
 \asymp\sum_{k=0}^{\infty}(k+1)^{-(p+\alpha)/(p-1)}<\infty .
\]
This requires \(\alpha>-1\). A constant symbol gives the zero operator.

If \(\alpha=p-1\), then \(w_m^{-1/(p-1)}\asymp(m+1)^{-1}\) and
\(\sum_{k=0}^m w_k^{-1/(p-1)}\asymp\log(m+2)\).
Thus \(\mathcal D_{p,q}(g;w,v)\) is comparable to the \(r\)-th root
of the sum in \eqref{eq:lower-critical}. For the part with \(k>n\),
H\"older's inequality gives
\[
 (n+1)\sum_{k>n}\frac{|a_k|}{k+1}
 \lesssim (n+1)\left(\sum_{k>n}(k+1)^{-1-p'}\right)^{1/p'}
              \|a\|_{\ell^p(w)}
 \lesssim \|a\|_{\ell^p(w)} .
\]
Thus the norm of the part with \(k>n\) is bounded by a constant times
\[
 \left(\sum_{n\ge0}|b_{n+1}|^qv_n\right)^{1/q}
 \lesssim \mathcal D_{p,q}(g;w,v),
\]
where the last estimate follows from the term \(m=0\) in
\eqref{eq:lower-A}. The triangular estimates in the proof of
Theorem~\ref{thm:lower} now give \(\|\hg\|\asymp\mathcal D_{p,q}(g;w,v)\).

Finally, if \(\alpha>p-1\), then
\(\sum_{k\ge0}w_k^{-1/(p-1)}<\infty\), so H\"older's inequality gives
\(\sum_{k\ge0}|a_k|\lesssim\|a\|_{\ell^p(w)}\). Using
\((n+1)/(n+k+1)\le1\) in the coefficient formula gives
\[
 \|\hg f\|_{\ell_A^q(v)}
 \lesssim\left(\sum_{n\ge0}|b_{n+1}|^qv_n\right)^{1/q}
          \|f\|_{\ell_A^p(w)} .
\]
Taking \(f=1\) gives \(\widehat{\hg 1}(n)=b_{n+1}\) and yields the
reverse norm estimate.
\end{proof}

\begin{corollary}\label{cor:lower-classical}
Let \(1<q<p<\infty\), \(w_k\asymp(k+1)^\alpha\), and \(v_n\asymp(n+1)^\beta\), where
\(\alpha,\beta\in\mathbb R\). The classical Hilbert operator
\(\mathcal H:\ell_A^p(w)\to\ell_A^q(v)\) is bounded if and only if
\[
 \alpha>-1
 \quad\text{and}\quad
 \frac{\beta+1}{q}<\min\!\left\{\frac{\alpha+1}{p},\,1\right\}.
\]
\end{corollary}
\begin{proof}
For \(g(z)=-\log(1-z)\) we have \(b_{n+1}=1/(n+1)\) and
\(\hg=\mathcal H\). If \(-1<\alpha<p-1\), the block in
\eqref{eq:lower-dyadic} satisfies
\[
 D_j\asymp 2^{j((\beta+1)/q-(\alpha+1)/p)}.
\]
Thus \(D\in\ell^r\) precisely when the exponent is negative.
For \(\alpha\ge p-1\), testing on \(f=1\) requires
\(\sum_n(n+1)^{\beta-q}<\infty\), or \(\beta<q-1\).
This condition suffices when \(\alpha>p-1\) by
Corollary~\ref{cor:lower-critical}. When \(\alpha=p-1\) and
\(\beta<q-1\), we have
\(\sum_{n\ge m}(n+1)^{\beta-q}\asymp(m+1)^{\beta-q+1}\).
The exponent \(\beta-q+1\) is negative, so the sum in
\eqref{eq:lower-critical} also converges. For \(\alpha\le-1\),
Corollary~\ref{cor:lower-critical} excludes every nonconstant symbol.
\end{proof}



\section*{Conflicts of Interest}
The authors declare that there is no conflict of interest.

\section*{Funding}
 The  second author was supported by the National Natural Science Foundation of China
(No.12601226)



\section*{Availability of data and materials}
Data sharing not applicable to this article as no datasets were generated or analysed during
the current study: the article describes entirely theoretical research.




\pdfbookmark[1]{ References}{4}
 \end{document}